\documentclass[11pt]{amsart}
\usepackage{amssymb}
\usepackage{booktabs}
\usepackage{tikz}
\usepackage[margin=1.2in]{geometry}
\usepackage[hidelinks]{hyperref}

\newtheorem{theorem}{Theorem}[section]
\newtheorem{lemma}[theorem]{Lemma}
\newtheorem{proposition}[theorem]{Proposition}
\newtheorem{corollary}[theorem]{Corollary}
\newtheorem*{maintheorem}{Main Theorem}
\theoremstyle{definition}

\theoremstyle{remark}
\newtheorem{remark}[theorem]{Remark}

\newcommand{\F}{\mathbb{F}}
\newcommand{\Z}{\mathbb{Z}}
\newcommand{\inv}{^{-1}}
\newcommand{\Gf}{G_4}
\newcommand{\Gs}{G_7}
\newcommand{\Rtt}{R_{22}}
\newcommand{\PSL}{\mathrm{PSL}}

\begin{document}

\title[The Gilbert--Howie groups $H(9,4)$ and $H(9,7)$ are finite]
      {The Gilbert--Howie groups $H(9,4)$ and $H(9,7)$ are finite}
\author{Tomas Rokicki}
\email{rokicki@gmail.com}
\date{December 2026}

\begin{abstract}
Among the $9579$ group presentations whose relators have total length $11$,
exactly two resist routine methods:
\[
  \Gs=\langle a,b \mid a^3,\ a b a b^{3} a\inv b\inv\rangle,
  \qquad
  \Gf=\langle a,b \mid a^3,\ a b a b^{-3} a\inv b\inv\rangle .
\]
We show that both are finite, of orders $333$ and $86184$.  They are the
extensions, by the shift of order $9$, of the two Gilbert--Howie groups
whose structure was left undetermined by Chinyere and Williams, and so
$H(9,7)\cong\Z_{37}$ and $H(9,4)\cong \Z_{19}\times\PSL(2,8)$.  For $\Gs$ the
proof is one derived relator and a coset enumeration.  For $\Gf$ it has four
steps: an element $t$ satisfies $t^3=1$; it has at most $28$ conjugates, all
of which commute; modulo $t$ the group has order $86184$, by a large
Knuth--Bendix completion (about $1.8\times 10^8$ rules); and $t=1$, by a
calculation in $\F_3^{28}$.  The argument
uses only elementary group theory, and both the derivation of the decisive
relator of $\Gf$ from its two defining relators and the order of $\Gf$
have been checked by a program whose soundness is proved in Lean~4.
The proof for $\Gf$ was found by the author working with an AI system,
Claude Fable~5.2.  The key steps of the argument, the software and the first
draft of this paper are the system's; the direction of the search, the
editing and review, and the responsibility for correctness are the
author's.  Section~\ref{sec:ai} says who did what.
\end{abstract}

\maketitle

\section{Introduction}

\subsection{Short presentations}

In June 2024 Allan Wechsler asked on the \emph{math-fun} mailing list
\cite{wechsler}: if a finite group has a presentation whose relators have
total length $n$, how large can the group be?  Write $f(n)$ for the largest
such order.  (The values found here are sequence A403614 of the OEIS
\cite{oeis}.)  To compute $f(n)$ one has to decide, for every presentation of
total length $n$, whether the group it defines is finite, and if so find its
order.

We carried this out for $n\le 11$.  Throughout, a presentation is a finite
set of relators in generators $a,b,c,\dots$ and their inverses, and its
\emph{length} is the total number of letters in its relators, so that
$a^k$ counts as $|k|$ letters.  For example,
$\langle a,b\mid a^3,\ abab^{-3}a^{-1}b^{-1}\rangle$ has length $3+8=11$.
Two presentations
are regarded as the same if they differ by reordering the relators, by
rotating or inverting a relator, or by renaming generators (including
exchanging a generator with its inverse).  We leave out presentations that
obviously define an infinite group or a group with a shorter presentation:
those with a relator that is not cyclically reduced, a repeated relator or a
relator of length one; those with a relator of length two in two different
generators; those in which some generator occurs exactly once; those with
fewer relators than generators; and those whose generators split into two
sets not linked by any relator.

\begin{table}[h]
\centering
\begin{tabular}{rrrrrl}
\toprule
$n$ & presentations & finite & infinite & $f(n)$ & attained by\\
\midrule
1 & 0 & 0 & 0 & 1 & (empty presentation)\\
2 & 1 & 1 & 0 & 2 & $a^2$\\
3 & 1 & 1 & 0 & 3 & $a^3$\\
4 & 1 & 1 & 0 & 4 & $a^4$\\
5 & 3 & 3 & 0 & 5 & $a^5$\\
6 & 12 & 7 & 5 & 6 & $a^6$ and two others\\
7 & 33 & 26 & 7 & 9 & $a^3,\ ab^3$\\
8 & 115 & 70 & 45 & 27 & $a^3,\ aba\inv b^2$\\
9 & 414 & 298 & 116 & 144 & $a^3,\ abab^{-3}$\\
10 & 1950 & 1160 & 790 & 1080 & $a^3,\ abab^{-4}$\\
11 & 9579 & 6327 & 3252 & 2361960 & $a^4,\ ababbab\inv$ and one other\\
\bottomrule
\end{tabular}
\medskip
\caption{Presentations of total relator length $n$.}\label{tab:census}
\end{table}

Table~\ref{tab:census} gives the result.  Standard tools settle almost
everything: a group with infinite abelianisation is infinite; if coset
enumeration over the trivial subgroup terminates the group is finite and we
have its order; and otherwise one looks for a subgroup of small index with
infinite abelianisation.  For $n\le 10$ this decides every presentation, and
for $n=11$ it decides $9577$ of the $9579$.  The two that remain are the
groups $\Gs$ and $\Gf$ of the abstract.  This paper is about those two
groups.

A closely related census, made independently, is Pestov's enumeration
\cite{pestov} of the $28551$ \emph{monoid} presentations
$\langle a,b\mid u_1=v_1,\ u_2=v_2\rangle$ with
$|u_1|+|v_1|+|u_2|+|v_2|\le 11$, decided by Knuth--Bendix completion with
certificates.  The two measures of length differ, since a monoid presentation
has no inverse letters, but the same presentations turn out to be the hard
ones.  The largest finite monoids of lengths $10$ and $11$ in \cite{pestov}
have $1083$ and $2361964$ elements, against $f(10)=1080$ and
$f(11)=2361960$.  The monoid
$\langle a,b\mid aaa=1,\ ababbb=ba\rangle$, whose group is $\Gs$, has $336$
elements, and the finiteness of $\langle a,b\mid aaa=1,\ babbb=aba\rangle$,
whose group is $\Gf$, is left open there.  In such a monoid $M$ the element
$b^9$ is a central idempotent, $bM$ is a copy of the group, and the only
elements outside $bM$ are $1$, $a$ and $a^2$; so by the Main Theorem below
this monoid is finite, with $86187$ elements.  (We thank S.~Pestov for this
argument, and for confirming the count by completing the monoid presentation
with the relation $b\,\Rtt=b$ added, $\Rtt$ being written in positive words.)

\subsection{Gilbert--Howie groups}

For integers $n\ge 1$ and $m$ the \emph{Gilbert--Howie group} is
\[
  H(n,m)=\langle x_0,\dots,x_{n-1}\mid x_i x_{i+m}=x_{i+1}\ (0\le i<n)\rangle,
\]
with subscripts read modulo $n$ \cite{gilberthowie}.  These cyclically
presented groups have been studied extensively; see
\cite{williams2012,bogleywilliams,bew} and the references there.  They
belong to the larger class of groups of Fibonacci type, and two of them have
resisted every classification of that class.  Howie and Williams
\cite{howiewilliams} write that ``it is not known whether the groups
$H(9,4)$, $H(9,7)$ are finite or infinite''.  Chinyere and Williams
\cite{chinyerewilliams} classify the hyperbolic groups of Fibonacci type and
show that the Tits alternative holds, and state that ``the only unresolved
cases for hyperbolicity and for the Tits alternative are the groups
$H(9,4)$, $H(9,7)$''; in their Table~1 the entries for the order of these two
groups are question marks.

The same two groups arise in Edjvet's study \cite{edjvet} of the relative
presentations $\langle G, x\mid x^2 g x\inv h\rangle$.  His classification
leaves three exceptional cases, which in the notation of the survey
\cite[Theorem~4.16 of the arXiv version]{bew} are (E-E1) $|g|=9$, $h=g^{3}$;
(E-E2) $|g|=9$,
$h=g^{-3}$; and (E-E3) $|g|=8$, $h=g^{2}$.  Case (E-E3) defines a finite
solvable group of order $2361960$, a fact ``essentially first observed'' by
Bardakov and Vesnin \cite{bardakovvesnin}; see \cite[Example~4.2(c)]{bew}.
Cases (E-E1) and (E-E2) are the relative presentations of the extensions of
$H(9,4)$ and $H(9,7)$ by the shift, and Merzenich \cite[Theorems~A
and~B]{merzenich} showed that neither is aspherical.
The group of case (E-E3) is likewise the extension by the shift of
$H(8,3)$, which has order $3^{10}\cdot 5$ \cite[Table~1]{chinyerewilliams}.
So the largest group of the census at $n=11$ and the two hard ones are the
extensions by the shift of $H(8,3)$, $H(9,4)$ and $H(9,7)$ respectively.

The shift $x_i\mapsto x_{i+1}$ is an automorphism of $H(n,m)$ of order
dividing $n$.  As we show in Section~\ref{sec:lemma1}, $\Gs$ and $\Gf$ are
the extensions of $H(9,7)$ and $H(9,4)$ by the shift.  So the two hard cases
of the census and the two open cases of \cite{chinyerewilliams} are the same
problem.

\subsection{Results}

Let
\[
  \Rtt=(a b\inv)^2 a b^{-2} a\inv b^{2} a b\inv a b a\inv b\inv
       a b\inv a\inv b\inv a\inv b\inv ,
\]
a word of length $22$, and let $z=b a\inv b\inv a$.

\begin{maintheorem}
\begin{enumerate}
\item $\Gs$ has order $333$, and $H(9,7)$ is cyclic of order $37$.
\item In $\Gf$ the relation $\Rtt=1$ holds.  Consequently $\Gf$ has order
  $86184=9\cdot 19\cdot 504$, the element $z$ has order $171$, and
  $H(9,4)\cong\Z_{19}\times\PSL(2,8)$, of order $9576$.
\end{enumerate}
\end{maintheorem}

\begin{figure}[ht]
\centering
\begin{tikzpicture}[x=1cm,y=1cm,
  every node/.style={align=center,inner sep=3pt,font=\small},
  idx/.style={font=\scriptsize,inner sep=1.5pt,fill=white}]
\node (G)   at (0,6.2)    {$\Gf$\\$86184$};
\node (N)   at (0,4.6)    {$(\Z_{19}\rtimes\Z_3)\times\PSL(2,8)$\\$28728$};
\node (H)   at (-2.0,3.0) {$H(9,4)=\Z_{19}\times\PSL(2,8)$\\$9576$};
\node (P)   at (-3.6,1.3) {$\PSL(2,8)$\\$504$};
\node (M)   at (2.0,1.9)  {$\Z_{19}\rtimes\Z_3$\\$57$};
\node (Z)   at (2.0,0.2)  {$\Z_{19}=\langle z^9\rangle$\\$19$};
\node (E)   at (-0.8,-1.2) {$1$};
\node (S)   at (4.4,3.6)  {$S=\langle z,g\rangle$\\$3078$};
\node (C)   at (5.2,1.6)  {$\langle z\rangle$\\$171$};
\draw (G) -- node[idx]{$3$} (N);
\draw (N) -- node[idx]{$3$} (H);
\draw (N) -- node[idx]{$504$} (M);
\draw (H) -- node[idx]{$19$} (P);
\draw (H) -- node[idx,pos=0.45]{$504$} (Z);
\draw (M) -- node[idx]{$3$} (Z);
\draw (P) -- node[idx]{$504$} (E);
\draw (Z) -- node[idx]{$19$} (E);
\draw[dashed] (G) -- node[idx]{$28$} (S);
\draw[dashed] (S) -- node[idx]{$54$} (M);
\draw[dashed] (S) -- node[idx]{$18$} (C);
\draw[dashed] (C) -- node[idx]{$9$} (Z);
\end{tikzpicture}
\caption{The seven normal subgroups of $\Gf$, with their orders (solid
lines), and the two subgroups $\langle z\rangle<S$ on which the proof
rests, which are not normal (dashed lines).  A line joins a subgroup to a
subgroup contained in it and is labelled with the index.  Here
$z=ba\inv b\inv a$ and $g=a\inv b\inv a\inv b^3$; the cyclic group
$\langle z\rangle$ also lies in $H(9,4)$.}
\label{fig:lattice}
\end{figure}
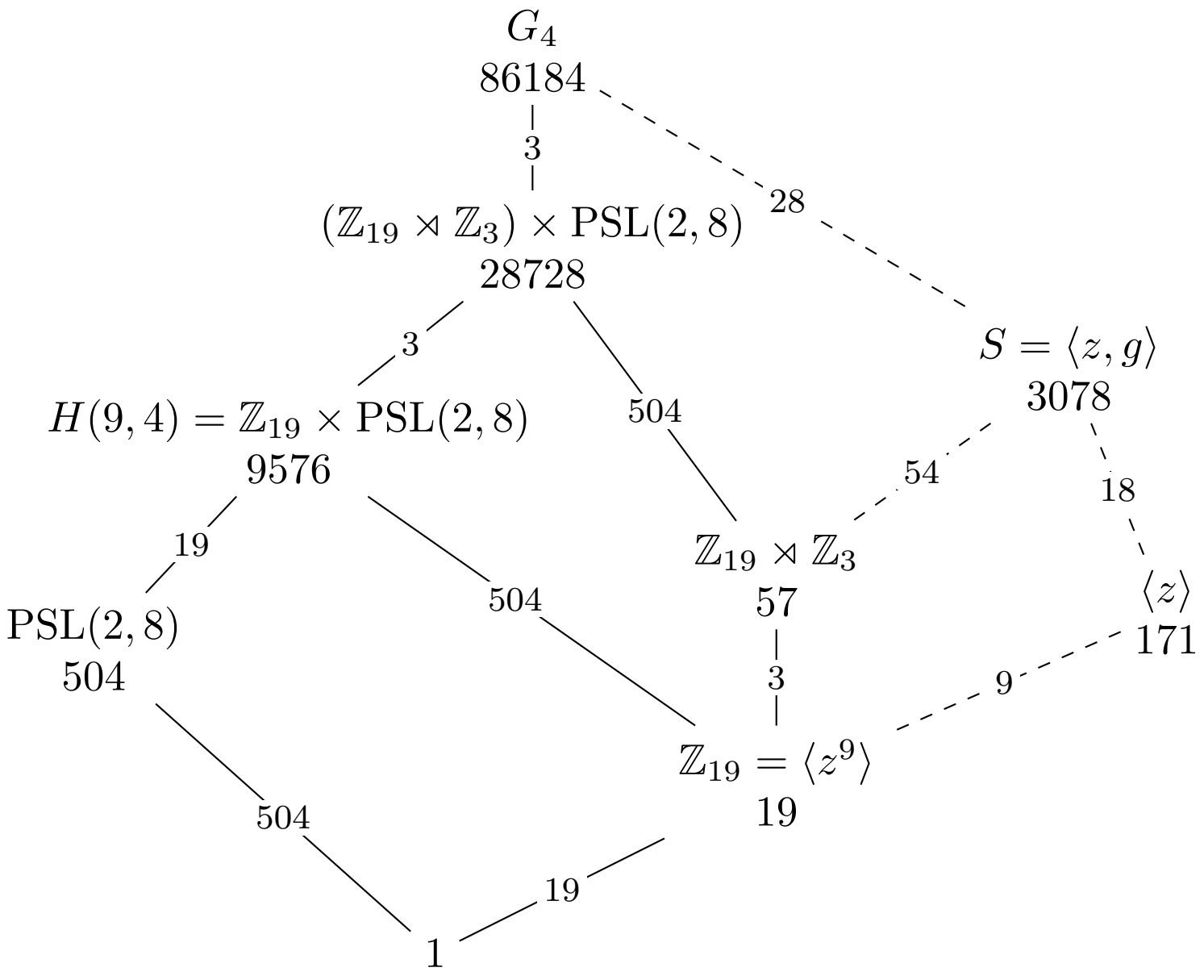

Figure~\ref{fig:lattice} shows the structure of $\Gf$ that results; it is
explained in Section~\ref{sec:structure}.

\emph{History of part (1).}  The presentation $\Gs$ was singled out by Kohl
\cite{kohl} in 2022 as one of the few of length~$11$ for which finiteness is
hard to decide.
Merzenich \cite{merzenich} proved that $H(9,7)$ has torsion, that it is a
$3$-manifold group if and only if it is cyclic of order $37$, and asked
(Question~5) whether it is; he showed that the extension is finite of order
$333$ if a certain element has order $9$ rather than $18$.  The order of
$\Gs$ was determined in 2024 \cite{mo}, without knowledge of the connection
with $H(9,7)$, and was confirmed independently by Pestov \cite{pestov}, who
gives a complete rewriting system of $24$ rules for the monoid with the same
presentation, with a certificate.  That $\Gs$ is the extension of $H(9,7)$ by
the shift, and hence that $H(9,7)\cong\Z_{37}$, was observed in August 2026
by Ustiuzhanina \cite{ustiuzhanina}; we found it independently in December
2026.  Independently of all this, A.~Rizzoli proved on 31 July 2026, at the
request of E.~A.~O'Brien, that $H(9,7)\cong\Z_{37}$ (personal
communication from Rizzoli).  Tietze transformations
reduce the presentation on nine generators to one on two generators; the
difficult step was to extract, from a rewriting computation with MAF, a
short certificate that the two generators
commute.  That proof was also found with the help of an AI system.

\emph{History of part (2).}  Both groups are recorded as unresolved by
Cavicchioli, O'Brien and Spaggiari \cite[Section~5.2]{cos}.  O'Brien
(2009, reported in
\cite[Section~4]{williams2012}) found that $H(9,4)$ has derived quotient
$\Z_{19}$ and maps onto $L=\PSL(2,8)\times\Z_{19}$, and observed that the
kernel $K$ of this map is perfect and is the normal closure of a single
element; in the words of \cite{williams2012}, ``it is not known if $K$ is
infinite, finite, or trivial''.  Part (2) says that $K$ is trivial.  The
finiteness of $\Gf$ is also Open Question~1 of \cite{pestov}.
After this paper was written we learned from Rizzoli (personal
communication) that by August 2026 he had obtained $z^{513}=1$ and had
established that the subgroup $S=\langle z,g\rangle$ has index $28$ and
centralises $t=z^{171}$.  These are Steps~1 and~2 of the proof given here
(Sections~\ref{sec:torsion} and~\ref{sec:conj}); they were found
independently.  The computation of Step~3 he did not complete.

\begin{corollary}
$f(11)=2361960$, and for every presentation of total length at most $11$ it
is known whether the group is finite, and if so what its order is.
\end{corollary}

\begin{corollary}
The two groups of Fibonacci type left undetermined in
\cite{chinyerewilliams} are finite; in particular they are hyperbolic, and
not non-elementary hyperbolic.  The group $H(9,4)$ has torsion and contains
no Baumslag--Solitar subgroup.
\end{corollary}

Whether $H(9,4)$ is torsion-free is Question~3 of Merzenich's thesis
\cite{merzenich}, which also proves that $H(9,4)$ is not a $3$-manifold
group.  By \cite[Theorem~G]{merzenich} and the Main Theorem, $H(9,7)$ is a
$3$-manifold group, which completes the classification of the $3$-manifold
groups among the groups of Fibonacci type begun in \cite{howiewilliams}.
Lemma~2.20 of \cite{chinyerewilliams} states that if every finite subgroup of
$H(9,4)$ has order at most $2$, then $H(9,4)$ contains the Baumslag--Solitar
group $BS(1,-8)$ and hence is not hyperbolic.

The proof of that lemma rests on a relation found by Merzenich
\cite[Section~5.4]{merzenich} by means of spherical pictures: in the group
$\langle g,x\mid g^9,\ x^2gx\inv g^3\rangle$ there is an element $w$ with
$w(g^4x)w\inv=(g^4x)^{-8}$.  Putting $g=b$ and $x=a\inv b\inv$ turns this
presentation into that of $\Gf$, and $g^4x=b^4a\inv b\inv$ is conjugate to
$b^3a\inv=a\inv b\inv a b$, a cyclic rotation of $z$.  So Merzenich's
relation is, up to conjugation, the relation $czc\inv=z^{-8}$ of
Lemma~\ref{lem:czc}, which is
the starting point of our proof.

\subsection{About the proof}\label{sec:standard}

The group $\Gf$ is small, but it is surprisingly hard to handle by
machine.  Coset enumeration over the trivial subgroup does not finish with
$2^{31}$ cosets, and Knuth--Bendix completion shows no sign of finishing
after $6.1\times 10^{9}$ rules.  The proof goes round this obstacle by way
of the element $t=z^{171}$.

\emph{The argument in brief.}  This paragraph is written for readers at home
in the standard language of group theory, and it may be all that such a
reader needs.  Other readers can pass over it: everything in it is proved
again, in more elementary terms, in
Sections~\ref{sec:torsion}--\ref{sec:order}.  Let
$c=a b\inv a\inv\,b^3\,a b a\inv$, a conjugate of $b^3$, and
$g=a\inv b\inv a\inv b^3$.  Rewriting with a few tens of thousands of
Knuth--Bendix rules gives $czc\inv=z^{-8}$ and $gtg\inv=t$
(Lemmas~\ref{lem:czc} and~\ref{lem:gt}).  Since $c^3=1$, the first relation
gives $z^{513}=1$, so $t^3=1$.  Let $S=\langle z,g\rangle$.  Coset
enumeration in $\Gf$ shows that $S$ has index $28$ (with ACE, $771$ cosets
are defined), and $S$ centralises $t$, so $t$ has at most $28$ conjugates.
Let $G_3=\Gf/\langle\!\langle\Rtt\rangle\!\rangle$, which has order $86184$
by coset enumeration, and let $K$ be the kernel of $\Gf\to G_3$.  The image
of $S$ in $G_3$ also has index $28$, so $K\le S$; and $t\in K$ because $z$
has order $171$ in $G_3$.  Hence every conjugate of $t$ lies in
$K\le S\le C(t)$, and the normal closure $A$ of $t$ is an elementary abelian
$3$-group of rank at most $28$, central in $K$.  The one large computation
is a Knuth--Bendix completion of the presentation
$\langle a,b\mid a^3,\ abab^{-3}a\inv b\inv,\ z^{171}\rangle$ of $\Gf/A$: the
rewriting system grows to $1.8\times 10^8$ rules before it collapses to a
confluent system of $32563$ rules, and it shows that $\Gf/A$ has order
$86184$ (Theorem~\ref{thm:gbar}).  So $K=A$.  Finally, the abelianisation of
$K$, computed by the Reidemeister--Schreier method, is trivial.  So $K$ is
abelian and perfect, hence trivial, and $\Gf=G_3$.

The body of the paper proves the same thing with less machinery.  The proof
for $\Gf$ given there uses words, conjugation, the notion of a normal
subgroup, and linear algebra over $\F_3$; it does not use quotient groups,
presentations of subgroups, or any knowledge of $\PSL(2,8)$.  In particular
the statement ``$K$ is perfect'' is replaced by one explicit relation among
vectors of length $28$ over the field of three elements
(Section~\ref{sec:order}).  This is not only a matter of taste: it is
what made it possible to formalise the argument.  Section~\ref{sec:lean}
describes a proof, checked in Lean~4 from the axioms of a group alone, that
$\Rtt=1$ in every group generated by elements $a,b$ with $a^3=1$ and
$abab^{-3}a\inv b\inv=1$, and that the group defined by these two relators
has exactly $86184$ elements.  The large computation enters that proof only
as a certificate, which is checked and need not be trusted.

The proof for $\Gf$ has four steps, one to a section.
Table~\ref{tab:plan} lists them, with the way each is proved and what checks
it.

\begin{table}[h]
\centering\small
\begin{tabular}{llll}
\toprule
step & statement & proved by & checked by\\
\midrule
1 (\S\ref{sec:torsion}) & $t^3=1$ &
  one relation by rewriting; & Lean\\
 & & three lines by hand & \\
2 (\S\ref{sec:conj}) & $t$ has at most $28$ conjugates, &
  a coset table; commutation & Lean\\
 & and they commute & relations by rewriting & \\
3 (\S\ref{sec:gbar}) & modulo $t$, the group has & (a), (b):
  derivations taken from & (a), (b): Lean, and a\\
 & order $86184$ & a Knuth--Bendix completion; & short script;\\
 & & (c): coset enumeration & (c): ACE and GAP;\\
 & & & Lean (\S\ref{sec:leanorder})\\
4 (\S\ref{sec:order}) & $t=1$, so $|\Gf|=86184$ &
  linear algebra in $\F_3^{28}$ & Lean\\
\bottomrule
\end{tabular}
\medskip
\caption{The proof for $\Gf$.  In step~3, (a), (b), (c) are the parts of
Theorem~\ref{thm:gbar}.}\label{tab:plan}
\end{table}

\subsection{Conventions and prerequisites}\label{sec:background}

We assume familiarity with group presentations, with coset enumeration
(Todd--Coxeter) and Knuth--Bendix completion, and with the standard
algorithms for finite permutation groups; nothing else beyond a first course
in group theory is needed.  The hyperbolic groups, Tits alternative,
aspherical presentations and Baumslag--Solitar groups mentioned above only
explain where the problem comes from.

We write $x^y=y\inv x y$ and $[x,y]=x\inv y\inv xy$.  In tables and in
program input a capital letter denotes the inverse of a generator, so that
the relators of $\Gf$ are \texttt{aaa} and \texttt{abaBBBAB}.  A relation
$W=1$ is a \emph{consequence} of relations $r_i=1$ if it holds in the group
they present, that is, if $W$ is freely equal to a product of conjugates
$w\inv r_i^{\pm1}w$.  For coset enumeration we used ACE \cite{ace} and GAP
\cite{gap}, which agree in every case reported.  Knuth--Bendix completion
always uses the shortlex ordering.

\section{The two groups as extensions of $H(9,7)$ and $H(9,4)$}
\label{sec:lemma1}

\begin{lemma}\label{lem:b9}
In $\Gs$ and in $\Gf$ we have $b^9=1$.  More precisely, in each group the
relation $a^3=1$ may be replaced by $b^9=1$ without changing the group.
\end{lemma}

\begin{proof}
The second relators say $abab^{3}=ba$ in $\Gs$ and $abab^{-3}=ba$ in $\Gf$,
that is,
\[
   b^{\pm3}=(ba)\inv\, a\inv\,(ba).
\]
So in both groups $b^3$ or its inverse is a conjugate of $a\inv$, and
$a^3=1$ if and only if $b^9=1$.
\end{proof}

\begin{lemma}\label{lem:semidirect}
Let $m\in\{4,7\}$ and let $E_m$ be the semidirect product of $H(9,m)$ by a
cyclic group $\langle s\rangle$ of order $9$ acting by the shift,
$s x_i s\inv=x_{i+1}$.  (Its elements are the pairs $(h,s^k)$ with
$h\in H(9,m)$, and $H(9,m)$ is a normal subgroup of index $9$.)
Then there are isomorphisms
\begin{align*}
  E_7&\to\Gs, & s&\mapsto b, & x_i&\mapsto b^{\,i}\,a\,b^{-i}\cdot b^{3},\\
  E_4&\to\Gf, & s&\mapsto b, & x_i&\mapsto b^{\,i}\,a\,b^{-i}\cdot b^{-3}.
\end{align*}
In particular $|\Gs|=9\,|H(9,7)|$ and $|\Gf|=9\,|H(9,4)|$, and in each case
the elements $x_i$ generate a normal subgroup of index $9$ isomorphic to
$H(9,m)$.
\end{lemma}

\begin{proof}
The group $E_m$ has the presentation
\[
  \langle x_0,\dots,x_8,s\mid x_ix_{i+m}=x_{i+1},\ s^9,\ sx_is\inv=x_{i+1}
  \rangle .
\]
Eliminating $x_i=s^ix_0s^{-i}$ for $i=1,\dots,8$ leaves the generators
$x_0,s$ and the relators $s^9$ and $x_0s^mx_0s^{-m}=sx_0s\inv$ (the nine
relations $x_ix_{i+m}=x_{i+1}$ are conjugates of one another).

Now replace the generator $x_0$ by $u=x_0s^{m-1}$, so that $x_0=us^{1-m}$.
The relation becomes $u\,s\,u\,s^{1-2m}=s\,u\,s^{-m}$, that is,
\begin{equation}\label{eq:uniform}
   u\,s\,u\,s^{1-m}\,u\inv s\inv=1 .
\end{equation}
So $E_m=\langle u,s\mid s^9,\ u s u s^{1-m}u\inv s\inv\rangle$ for both
values of $m$.

Put $u=a$ and $s=b$.  For $m=7$ we have $s^{1-m}=s^{-6}=s^{3}$, and the
relator in \eqref{eq:uniform} is $abab^{3}a\inv b\inv$, the relator of
$\Gs$.  For $m=4$ we have $s^{1-m}=s^{-3}$, and the relator in
\eqref{eq:uniform} is $abab^{-3}a\inv b\inv$, the relator of $\Gf$.
In both cases Lemma~\ref{lem:b9} allows $s^9$ to be replaced by $a^3$.
\end{proof}

So the two groups differ by a single sign:
\[
  \Gs=\langle a,b\mid a^3,\ abab^{3}=ba\rangle,\qquad
  \Gf=\langle a,b\mid a^3,\ abab^{-3}=ba\rangle .
\]

\begin{remark}\label{rem:onesign}
Replacing $a$ by $a\inv$ gives the presentation
$\Gf\cong\langle a,b\mid a^3,\ aba\inv b^{3}ab\inv\rangle$.  Our
Knuth--Bendix computations were done in that form, and their results were
translated at the end by exchanging the two letters; the derivations and the
Lean sources that accompany this paper use the presentation and the letters
of the paper.
\end{remark}

For later use we note that in $\Gf$
\[
  z=ba\inv b\inv a=x_7\inv x_6 .
\]

\section{The group $\Gs$}\label{sec:g7}

\begin{theorem}\label{thm:g7}
$|\Gs|=333$, and $H(9,7)\cong\Z_{37}$.
\end{theorem}

\begin{proof}
First,
\begin{equation}\label{eq:g7rel}
   b^{-2}\,a\,b\,a\inv\,b^{-3}\,a\,b^{-2}=1\qquad\text{in }\Gs .
\end{equation}
Second, coset enumeration over the trivial subgroup in the presentation
\[
\langle a,b\mid a^3,\ abab^{3}a\inv b\inv,\
b^{-2}aba\inv b^{-3}ab^{-2}\rangle
\]
terminates with $333$ cosets.  By
\eqref{eq:g7rel} this presentation defines $\Gs$, so $|\Gs|=333$.  By
Lemma~\ref{lem:semidirect}, $|H(9,7)|=37$, and a group of prime order is
cyclic.
\end{proof}

The relation \eqref{eq:g7rel} was found, and is proved, by Knuth--Bendix
completion: with the shortlex ordering the presentation of $\Gs$ has a
confluent rewriting system of $225$ rules, with $333$ irreducible words.
Three independent programs reach it (\texttt{kbprog} from KBMAG \cite{kbmag},
MAF \cite{maf}, and the program \texttt{kbx} described in
Section~\ref{sec:kbx}).  The computation is not long, but it was delicate.
Until 2026, KBMAG by default tidied its equations after every $100$ new
ones.  Each tidying pass scans every equation, so the running time grows
as the square of the number of equations, and here that number reaches
several million (about ten million with the present default settings): we
estimate that such a run would take more than four
days.  If the interval between tidying passes is made large
(\texttt{-t 1000000}) the run finishes in a few minutes.  The author
reported this to the maintainers in 2024, and since version 1.6.0 KBMAG
lengthens the interval as the system grows; with that change the default
settings finish in nine minutes.  (Our copy is version 1.5.11 with the
same change applied.)  This sensitivity is why $\Gs$ survived the routine
methods for so long.
We have also extracted from the \texttt{kbx} run (confluent with $225$ rules
after $4.55$ million rules created) a derivation of \eqref{eq:g7rel} from the
two relators of $\Gs$, in the format of Section~\ref{sec:gbar}: it has
$37\,501$ steps, the longest relator in it has $112$ letters, and it is
accepted both by the script of Section~\ref{sec:gbar} and, written as a chain
of rewriting steps, by the Lean checker of Section~\ref{sec:lean}.

\section{Step 1: $t^3=1$}\label{sec:torsion}

From here to Section~\ref{sec:order} all calculations are in $\Gf$.  Recall
that $z=ba\inv b\inv a$, and put $t=z^{171}$.  The first step is

\begin{theorem}\label{thm:z513}
$z^{513}=1$.  Hence $t^3=1$.
\end{theorem}

The proof needs one relation.  Let
\[
  c=a b\inv a\inv\,b^3\,a b a\inv .
\]

\begin{lemma}\label{lem:czc}
$c\,z\,c\inv=z^{-8}$.
\end{lemma}

\begin{proof}
By rewriting, as described at the end of this section.
\end{proof}

\begin{proof}[Proof of Theorem~\ref{thm:z513}]
The element $c=(a b\inv a\inv)\,b^3\,(a b\inv a\inv)\inv$ is a conjugate of
$b^3$, so $c^3=1$ by Lemma~\ref{lem:b9}.  Applying Lemma~\ref{lem:czc} three
times,
\[
  z=c^3zc^{-3}=z^{(-8)^3}=z^{-512}.
\]
So $z^{513}=1$, and $513=3\cdot 171$.
\end{proof}

Step~2 needs one more relation of the same kind.  Let
\[
  g=a\inv b\inv a\inv b^3 .
\]

\begin{lemma}\label{lem:gt}
$g\,t\,g\inv=t$.
\end{lemma}

\begin{proof}
By rewriting, as described next.
\end{proof}

Both lemmas are proved by rewriting: a Knuth--Bendix run on the presentation
of $\Gf$, stopped early, already contains enough rules to reduce
$czc\inv z^{8}$ and $gtg\inv t\inv$ to the empty word.  With KBMAG, $59430$
equations suffice for both; with \texttt{kbx}, $20000$ rules suffice for
Lemma~\ref{lem:gt}.  For Lemma~\ref{lem:czc} we have in addition extracted
an explicit derivation from the two relators, a list of $167$ relators in
the format of Section~\ref{sec:gbar}; Lemma~\ref{lem:gt} is covered by the
certificate described in Section~\ref{sec:lean}.

Both relations were found by computer search.  The first was prompted by
Merzenich's relation, as reported in Lemma~2.20 of \cite{chinyerewilliams}:
we searched the known quotient of order $86184$ for short words that
conjugate $z$ to $z^{-8}$ there, and tested each of the resulting identities
against a partial rewriting system for $\Gf$.  Two were confirmed.  The
shorter of the two conjugators is $c$, and only afterwards did we notice
that it is a conjugate of $b^3$.  For Lemma~\ref{lem:gt} the quotient gives
no guidance, because $t=1$ there.  We tested all $1778$ reduced words of
length at most $7$ for commuting with $t$, again by rewriting, and then used
coset enumeration to pick out, among the $44$ that provably commute, a
word $g$ for which $\langle z,g\rangle$ has finite index, namely $28$.

\begin{remark}
Similarly $wzw\inv=z^{-2}$ for $w=a\inv b^{-2}a\inv$ (a derivation with $7$
lines).  We do not need this.
\end{remark}

\section{Step 2: $t$ has at most $28$ conjugates, and they commute}\label{sec:conj}

The idea is this.  The elements $z$ and $g$ commute with $t$
(Lemma~\ref{lem:gt}), so every element of the subgroup $S=\langle z,g\rangle$
does, and, for any $r\in\Gf$, the conjugate $r\inv t\,r$ depends only on
the coset $Sr$.  Coset
enumeration shows that $S$ has $28$ cosets; so $t$ has at most $28$
conjugates.

\subsection{The coset table}

Table~\ref{tab:coset} is the coset table of $S$.  It lists $28$ words
$r_0,\dots,r_{27}$ in $a,b$ and their inverses, with $r_0$ the empty word,
which represent the cosets $Sr_i$; and for each $i$ and each letter
$x\in\{a,a\inv,b,b\inv\}$ a number $i\cdot x\in\{0,\dots,27\}$, the number of
the coset $Sr_ix$.  For a word
$w=x_1x_2\cdots x_k$ put $i\cdot w=(\cdots((i\cdot x_1)\cdot x_2)\cdots)
\cdot x_k$.

\begin{table}[h]
\centering\small
\begin{tabular}{rlrrrrcrlrrrr}
\toprule
$i$ & $r_i$ & $a$ & $a\inv$ & $b$ & $b\inv$ & \quad &
$i$ & $r_i$ & $a$ & $a\inv$ & $b$ & $b\inv$\\
\midrule
0 & $1$ & 2 & 1 & 3 & 4 & & 14 & $\bar a\bar b\bar a$ & 6 & 12 & 12 & 18 \\
1 & $\bar a$ & 0 & 2 & 5 & 6 & & 15 & $a\bar b\bar a$ & 7 & 16 & 15 & 15 \\
2 & $a$ & 1 & 0 & 6 & 7 & & 16 & $a\bar ba$ & 15 & 7 & 25 & 26 \\
3 & $b$ & 8 & 5 & 9 & 0 & & 17 & $a\bar b\bar b$ & 21 & 27 & 7 & 27 \\
4 & $\bar b$ & 11 & 10 & 0 & 12 & & 18 & $bab$ & 25 & 24 & 14 & 8 \\
5 & $\bar ab$ & 3 & 8 & 13 & 1 & & 19 & $bb\bar a$ & 9 & 20 & 22 & 23 \\
6 & $\bar a\bar b$ & 12 & 14 & 1 & 2 & & 20 & $bba$ & 19 & 9 & 26 & 21 \\
7 & $a\bar b$ & 16 & 15 & 2 & 17 & & 21 & $\bar b\bar ab$ & 27 & 17 & 20 & 10 \\
8 & $ba$ & 5 & 3 & 18 & 11 & & 22 & $\bar b\bar a\bar b$ & 23 & 13 & 10 & 19 \\
9 & $bb$ & 20 & 19 & 11 & 3 & & 23 & $\bar abb\bar a$ & 13 & 22 & 19 & 25 \\
10 & $\bar b\bar a$ & 4 & 11 & 21 & 22 & & 24 & $\bar abbb$ & 18 & 25 & 27 & 13 \\
11 & $\bar ba$ & 10 & 4 & 8 & 9 & & 25 & $a\bar bab$ & 24 & 18 & 23 & 16 \\
12 & $\bar b\bar b$ & 14 & 6 & 4 & 14 & & 26 & $a\bar ba\bar b$ & 26 & 26 & 16 & 20 \\
13 & $\bar abb$ & 22 & 23 & 24 & 5 & & 27 & $a\bar b\bar b\bar a$ & 17 & 21 & 17 & 24 \\
\bottomrule
\end{tabular}
\medskip
\caption{The words $r_i$ and the numbers $i\cdot x$.  Here $\bar a=a\inv$,
$\bar b=b\inv$.}\label{tab:coset}
\end{table}

The argument below does not rely on the correctness of the coset
enumeration, or on the description of the table just given.  It uses only
the following three facts about the table.

\begin{itemize}
\item[(T1)] $r_0$ is the empty word.
\item[(T2)] For every $k$, the word $r_k\inv\, z^{171}\, r_k$ satisfies
  $0\cdot(r_k\inv z^{171}r_k)=0$.
\item[(T3)] For every $i$ and every letter $x$, the element
  \[
     s(i,x)=r_i\,x\,r_{i\cdot x}\inv
  \]
  of $\Gf$ commutes with $t$.
\end{itemize}

(T1) is immediate.  (T2) is a finite check on the table, which involves no
group theory, and it can be done by hand.  For each letter $x$ the map
$i\mapsto i\cdot x$ is a permutation of $\{0,\dots,27\}$, and the
permutations for $x$ and $x\inv$ are inverse to each other.  The permutation
$i\mapsto i\cdot z$ belonging to $z=ba\inv b\inv a$ is
\[
 (0)\,(1,10,17,7,11,2,25,9,14)\,(3,13,15,26,21,8,22,20,19)\,
 (4,12,23,27,18,6,16,5,24),
\]
one fixed point and three cycles of length $9$.  Since $9$ divides $171$,
we have $i\cdot z^{171}=i$ for every $i$, and therefore
$0\cdot(r_k\inv z^{171}r_k)=0$ for every $k$.  (T3) is a statement about
$\Gf$.

\begin{lemma}\label{lem:schreier}
\textup{(T3)} holds.
\end{lemma}

Of the $112$ words $s(i,x)$, $54$ are trivial already in the free group.
Each of the others is shown to be equal in $\Gf$ to an explicit word in $z$
and $g$; since $z$ commutes with $t=z^{171}$ and $g$ commutes with $t$ by
Lemma~\ref{lem:gt}, (T3) follows.  The words in $z$ and $g$ (of length up to
$2818$) come from the modified Todd--Coxeter procedure in GAP, and each
equality is proved by rewriting, using fewer than $100000$ Knuth--Bendix
rules.  The whole of Lemma~\ref{lem:schreier}, together with $z^{513}=1$, is
contained in one certificate, checked as described in
Section~\ref{sec:lean}.

\subsection{Consequences}

Put
\[
   t_i=r_i\inv\, t\, r_i\qquad(0\le i\le 27),
\]
so that $t_0=t$ by (T1).

\begin{proposition}\label{prop:conj}
\begin{enumerate}
\item[(a)] For every word $w$ and every $i$, \ $w\inv t_i w=t_{i\cdot w}$.
  In particular every conjugate of $t$ in $\Gf$ is one of
  $t_0,\dots,t_{27}$.
\item[(b)] $t_it_j=t_jt_i$ for all $i,j$.
\item[(c)] $t_i^3=1$ for all $i$.
\end{enumerate}
\end{proposition}

\begin{proof}
(a) We claim that for every word $w$ and every $i$ there is an element
$s\in\Gf$ commuting with $t$ such that $r_iw=s\,r_{i\cdot w}$.  For the empty
word take $s=1$.  If $w=xw'$ with $x$ a letter, then
$r_ix=s(i,x)\,r_{i\cdot x}$ by the definition of $s(i,x)$, and by induction
$r_{i\cdot x}w'=s'\,r_{i\cdot w}$ with $s'$ commuting with $t$; so
$r_iw=s(i,x)s'\,r_{i\cdot w}$, and $s(i,x)s'$ commutes with $t$ by (T3).
Given the claim,
\[
  w\inv t_iw=(r_iw)\inv t\,(r_iw)=r_{i\cdot w}\inv s\inv t s\,r_{i\cdot w}
  =t_{i\cdot w}.
\]

(b) First, each $t_k$ commutes with $t$.  Indeed, apply the claim to $i=0$
and the word $w=r_k\inv z^{171}r_k$: by (T1) and (T2) we get
$w=s\,r_0=s$ with $s$ commuting with $t$, and $w$ represents $t_k$.  Now let
$i,j$ be arbitrary.  By (a), $r_i\,t_j\,r_i\inv=t_k$ with $k=j\cdot r_i\inv$,
and $r_i\,t_i\,r_i\inv=t$.  Since $t_k$ and $t$ commute, so do their
conjugates $t_j$ and $t_i$.

(c) $t_i^3=r_i\inv t^3r_i=1$ by Theorem~\ref{thm:z513}.
\end{proof}

Let $A$ be the subgroup of $\Gf$ generated by $t_0,\dots,t_{27}$.  By
Proposition~\ref{prop:conj}, $A$ is abelian, every element of $A$ has order
dividing $3$, and $A$ is normal in $\Gf$.  Let $V=\F_3^{28}$ with basis
$e_0,\dots,e_{27}$.  Then
\[
   \phi\colon V\to A,\qquad \phi\Bigl(\sum_i n_ie_i\Bigr)=\prod_i t_i^{\,n_i}
\]
is a well-defined homomorphism from the additive group of $V$ onto $A$: the
product does not depend on the order of the factors because the $t_i$
commute, it depends on the $n_i$ only modulo $3$ because $t_i^3=1$, and
$\phi(v+v')=\phi(v)\phi(v')$ for the same two reasons.  Let
words act on $V$ by permuting the basis, $e_i\cdot w=e_{i\cdot w}$.  (The
map $i\mapsto i\cdot x$ is a permutation of $\{0,\dots,27\}$ for each
letter $x$, and $i\cdot xx\inv=i$; this is again read off from the table.)
Then Proposition~\ref{prop:conj}(a) says
\begin{equation}\label{eq:equivariant}
   w\inv\,\phi(v)\,w=\phi(v\cdot w)\qquad\text{for all }v\in V
   \text{ and all words }w .
\end{equation}

\begin{corollary}\label{cor:finiteiff}
$|A|\le 3^{28}$, and $A$ is the smallest normal subgroup of $\Gf$
containing $t=z^{171}$.  Hence $\Gf$ is finite if and only if the group
$\Gf/A$, that is,
\[
\langle a,b\mid a^3,\ abab^{-3}a\inv b\inv,\ z^{171}\rangle
\]
is finite.
\end{corollary}

\section{Step 3: modulo $t$ the group has order $86184$}\label{sec:gbar}

By Corollary~\ref{cor:finiteiff} it is now enough to study $\Gf$ with the
relator $z^{171}$ added.  This is the one large computation of the paper.

\begin{theorem}\label{thm:gbar}
\begin{enumerate}
\item[(a)] The relation $\Rtt=1$ is a consequence of the relations $a^3=1$,
  $abab^{-3}a\inv b\inv=1$ and $z^{171}=1$.
\item[(b)] The relation $z^{171}=1$ is a consequence of the relations
  $a^3=1$, $abab^{-3}a\inv b\inv=1$ and $\Rtt=1$.
\item[(c)] The group $\langle a,b\mid a^3,\ abab^{-3}a\inv b\inv,\ \Rtt\rangle$
  has order $86184$.
\end{enumerate}
Consequently $\langle a,b\mid a^3,\ abab^{-3}a\inv b\inv,\ z^{171}\rangle$ has
order $86184$.
\end{theorem}

Parts (a) and (b) together say that the relators $z^{171}$ and $\Rtt$ can be
exchanged.  Part (b) is used a second time in Section~\ref{sec:order}, where
it expresses $t$ in terms of $\Rtt$.

\begin{proof}
(c) Coset enumeration over the trivial subgroup terminates with $86184$
cosets, in a few seconds.

(a) and (b) are established by explicit derivations.  A derivation is a
list of words.  It begins with the given relators, and every later word $C$
comes with the numbers of two earlier words $A$, $B$ (either of which may be
inverted) and a word $U$, such that
\[
   C \text{ is } A\,U\,B\,U\inv
   \text{ after cancelling all pairs } xx\inv, \text{ read cyclically.}
\]
If $A=1$ and $B=1$ in a group then $AUBU\inv=1$, and neither cancellation
nor moving a letter from the front of a word to the back changes whether the
word is $1$; so every word in the list is $1$ in every group in which the
given relators are.  The derivation for (a) has $2\,461\,528$ lines and ends
with $\Rtt$; the one for (b) has $13\,624$ lines and ends with $z^{171}$.
Checking a line is a matter of comparing strings.  A script of about thirty
lines of Python does it in about twenty seconds, and so does the verified
checker of Section~\ref{sec:lean}.
\end{proof}

\subsection{How the derivation was found}\label{sec:kbx}

The derivation in Theorem~\ref{thm:gbar}(a) was extracted from a
Knuth--Bendix completion of the presentation
$\langle a,b\mid a^3,\ abab^{-3}a\inv b\inv,\ z^{171}\rangle$, with the shortlex
ordering and $a\inv<a<b<b\inv$.  We used our own program \texttt{kbx},
written for this problem.  It is not a general-purpose system like KBMAG
or MAF: it accepts only group presentations on two generators, with this
one ordering.  It is a
parallel implementation that stores the rules in an incrementally
maintained Aho--Corasick automaton \cite{ahocorasick} and represents the long common tails of
rules implicitly (about $127$ bytes per rule).

Three features make the computation feasible.  First, each round takes a
batch of new rules and forms their overlaps with all older rules; this part
only reads the rule set, so it is done by many processor cores at once, and
the results are merged in a fixed order, so that a run can be repeated
exactly.  Second, words are reduced with a single
Aho--Corasick automaton over all left-hand sides, at one table lookup per
letter, and the automaton is updated in place when a rule is added, instead
of being rebuilt.  The update is the incremental construction of Meyer
\cite{meyer}: each state records which states have it as their failure
state, and these inverse links locate the transitions that a new left-hand
side changes.  Third, most rules share long tails with other rules, and
these tails are not stored.  At the peak the rules occupy $34$ gigabytes;
neither of the two general-purpose programs we tried, each running on one
core, completed it in several days (see the remark below).

The rewriting system grows
steadily to about $1.8\times10^8$ rules and $34$ gigabytes, and then
collapses within a few seconds to a confluent system of $32563$ rules with
$86184$ irreducible words.  On $18$ processor cores this takes about $25$
minutes.

A large machine is not needed.  On a laptop with $64$ gigabytes of memory,
using $10$ threads, the same program completes the computation in $64$
minutes and $39$ gigabytes.  (That run was made in the letters of this
paper, so it is not one of the runs in the table below: it creates
$2.6\times10^8$ rules, and its confluent system has $32514$ rules, again
with $86184$ irreducible words.)

We ran the computation five times, varying the program and the input:
\begin{center}
\begin{tabular}{ll}
\toprule
configuration & rules created before the collapse\\
\midrule
version 15, 18 threads (twice, identical) & $178.6$ million\\
version 15, $a$ and $a\inv$ exchanged & $242.1$ million\\
version 15, implicit tails disabled & $207.9$ million\\
version 12 (earlier automaton code) & $231.9$ million\\
\bottomrule
\end{tabular}
\end{center}
All five end with a confluent system and $86184$ irreducible words (the
system for the exchanged ordering has $32338$ rules).

To obtain a derivation we repeated the first run with every rule recording
the rules it was derived from, and traced back from the rule that proves
$\Rtt=1$.  Only $207\,706$ of the $178\,560\,434$ rules created, about
$0.12\%$, are needed.  A second, identical run writes out the elementary
steps for those rules, and further programs turn them into a derivation in
the format described above, keeping only the lines that $\Rtt$ depends on.

None of these programs needs to be trusted: the only thing used in the proof
is that the derivation they produce is accepted by the checker.

\begin{remark}
We did not succeed in reproducing the completion with another program, on
a machine with $1.5$ terabytes of memory.  KBMAG was run three times, with
tidying intervals of $10^4$, $10^5$ and $10^6$.  Each run ended after
$39$, $77$ and $12$ hours respectively at the limit of about $2\times10^9$
states of its reduction automaton (state numbers are $32$-bit integers),
holding between $2.6\times10^8$
and $3.0\times10^8$ equations, with no sign of collapse.  MAF was
stopped after nearly eight days, with $5.0\times10^7$ equations in use and
the number still growing.  (Both
programs use one processor core.)  Coset enumeration with ACE overflows at
$2^{31}$ cosets.  An attempt to re-prove the $207\,706$
needed rules in stages with KBMAG stalled with $368$ rules unproved.
\end{remark}

\begin{remark}\label{rem:direct}
Without the relator $z^{171}$ the same program, run on the presentation of
$\Gf$ itself, reaches $6.1\times 10^{9}$ rules ($850$ gigabytes) with no sign
of collapse, and without proving either $z^{171}=1$ or $\Rtt=1$.
\end{remark}

\section{Step 4: $t=1$, and the order of $\Gf$}\label{sec:order}

Section~\ref{sec:gbar} showed that each of the relations $t=1$ and $\Rtt=1$
follows from the other.  That alone proves neither.  We now extract more
information from the two derivations themselves.  The idea is to replay them
inside $\Gf$, where neither $z^{171}$ nor $\Rtt$ is a relator, and to keep
track of the error: every use of the extra relator contributes a conjugate
of it, and by Section~\ref{sec:conj} these contributions can be recorded as
a vector in $V$, by means of the homomorphism $\phi\colon V\to A$.

The result is two different vectors, $e_0$ and a vector $\nu$, which $\phi$
sends to the same element $t$.  So $\phi$ sends their difference to $1$, and
the same holds for every image of the difference under the action of words.
Linear algebra over $\F_3$ then shows that $e_0$ itself is a combination of
these images.  Since $\phi(e_0)=t$, this gives $t=1$.

\begin{lemma}\label{lem:track}
Let $W$ be a word such that $W=1$ is a consequence of the relations $a^3=1$,
$abab^{-3}a\inv b\inv=1$ and $U=1$, where $U$ is a word with $U=\phi(\mu)$ in
$\Gf$ for some $\mu\in V$.  Then $W=\phi(\omega)$ in $\Gf$ for some $\omega$
in the span of the vectors $\mu\cdot w$, $w$ a word.
\end{lemma}

\begin{proof}
In the free group, $W$ is a product of conjugates $w_k\inv\rho_k^{\pm1}w_k$,
where each $\rho_k$ is one of the three relators.  In $\Gf$ the conjugates
of the first two relators are trivial, and
$w_k\inv U^{\pm1}w_k=\phi(\pm\mu\cdot w_k)$ by \eqref{eq:equivariant}.  So
$W=\phi(\omega)$, where $\omega$ is the sum of the vectors $\pm\mu\cdot w_k$
over those $k$ for which $\rho_k=U$.
\end{proof}

The vector $\omega$ can be computed while the derivation is being checked:
start with $\omega=0$, and each time the derivation uses a conjugate
$w\inv U^{\pm1}w$ of the extra relator, add $\pm\mu\cdot w$.

\begin{theorem}\label{thm:main}
In $\Gf$ we have $t=1$ and $\Rtt=1$.  Hence $|\Gf|=86184$.
\end{theorem}

\begin{proof}
\emph{(i)}  Apply Lemma~\ref{lem:track} to
Theorem~\ref{thm:gbar}(a), with $U=z^{171}$ and $\mu=e_0$.  We obtain
$\Rtt=\phi(\rho)$ in $\Gf$ for a vector $\rho\in V$.  For our derivation
\[
  \rho=(1,1,1,0,0,1,0,1,2,0,0,2,2,1,1,1,0,0,0,0,1,0,1,2,1,0,2,0).
\]

\emph{(ii)}  Apply Lemma~\ref{lem:track} to
Theorem~\ref{thm:gbar}(b), with $U=\Rtt$ and $\mu=\rho$.  We obtain
$t=\phi(\nu)$ for a vector $\nu\in V$.  For our derivation
\[
  \nu=(2,2,2,0,1,1,0,0,1,0,0,0,1,0,1,2,0,0,2,2,0,2,2,0,1,2,0,0).
\]

\emph{(iii)}  Let $v=e_0-\nu$.  Then $\phi(v)=t\,t\inv=1$, and so
$\phi(v\cdot w)=1$ for every word $w$, by \eqref{eq:equivariant}.  Let
$u_1,\dots,u_{31}$ be the words (the first two are the empty word)
\begin{center}
\begin{tabular}{l}
$1$, $1$, $a$, $a$, $b$, $b$, $a^2$, $ab$, $ab$, $ba$, $ba$, $b^2$, $b^2$,
$b^2a$, $ba^2$, $a^2ba$, $b^3$, $aba^2$,\\
$abab$, $abab$, $ab^3$, $ba^2b$, $baba$, $b^2a^2$, $b^2a^2$, $bab^2$, $bab^2$,
$b^3a$, $b^2ab$, $b^4$, $a^2bab$
\end{tabular}
\end{center}
A direct calculation with Table~\ref{tab:coset} gives
\[
   \sum_{k=1}^{31} v\cdot u_k=e_0\qquad\text{in }\F_3^{28}.
\]
Therefore $t=t_0=\phi(e_0)=\prod_k\phi(v\cdot u_k)=1$.

\emph{(iv)}  Since $t=1$, every $t_i=1$, so $A=1$ and
$\Rtt=\phi(\rho)=1$.  Thus $\Gf$ is the group of
Theorem~\ref{thm:gbar}(c), of order $86184$.
\end{proof}

The vectors $\rho$ and $\nu$ depend on the particular derivations, and have
no significance in themselves.  What matters is that the single vector $v$
and its images under the action of words span a subspace containing $e_0$
(in fact they span all of $V$).

\subsection{The structure of $\Gf$}\label{sec:structure}

Once $\Gf$ is known to be the finite group defined by the relators $a^3$,
$abab^{-3}a\inv b\inv$ and $\Rtt$, its structure is found by routine calculation
in a permutation representation.  One finds that $z$ has order $171$, the
largest order of any element of $\Gf$; that
the elements $x_i=b^{\,i}a\,b^{-i-3}$ generate a subgroup of order $9576$
isomorphic to $\Z_{19}\times\PSL(2,8)$; that each $x_i$ has order $171$; and
that the central factor $\Z_{19}$ is generated by $x_0^9$, and also by
$z^9$.  With Lemma~\ref{lem:semidirect} this completes the proof of the Main
Theorem:
\[
  H(9,4)\cong\Z_{19}\times\PSL(2,8),\qquad
  \Gf\cong(\Z_{19}\times\PSL(2,8))\rtimes\Z_9 .
\]

Some further facts, in the notation of Section~\ref{sec:standard}: $\Gf$
acts on the $28$ cosets of $S=\langle z,g\rangle$ as $\PSL(2,8)\rtimes\Z_3$,
of order $1512$, with $z$ acting as an element of order $9$; $S$ is the
normaliser of $\langle z\rangle$, of order $3078$; and the Schur multiplier
of $\Gf$ is trivial.

Figure~\ref{fig:lattice} shows how these subgroups fit together.  $\Gf$
has exactly seven normal subgroups.  The centraliser of $\PSL(2,8)$ is a
nonabelian group $\Z_{19}\rtimes\Z_3$ of order $57$, and the quotients of
$\Gf$ by $\PSL(2,8)$ and by this centraliser are the Frobenius group
$\Z_{19}\rtimes\Z_9$ of order $171$ and the group
$\PSL(2,8)\rtimes\Z_3$ of order $1512$.  Each has a quotient $\Z_3$, and
$\Gf$ is the group of pairs in
$(\PSL(2,8)\rtimes\Z_3)\times(\Z_{19}\rtimes\Z_9)$ whose two components
have the same image in $\Z_3$.  In particular $\Gf$ acts faithfully on
$28+19=47$ points.

\section{Formal verification}\label{sec:lean}

\subsection{The checker}

The checker for derivations in the format of Section~\ref{sec:gbar} is
written in Lean~4 \cite{lean}, using the core library only.  For a line
claiming that $C$ follows from $A$ and $B$ with the word $U$, it computes a
word $g$ and tests that $g\,C\,g\inv$ and $A\,U\,B\,U\inv$ become the same
word when all pairs $xx\inv$ are cancelled.  We prove in Lean that the
checker is sound: if it accepts a derivation, then every word in it
evaluates to the identity in every group and for every pair of elements
$a,b$ satisfying the given relators.  (Nothing needs to be proved about how
$g$ is found.)  A group here is simply a type with a multiplication, an
identity and an inverse satisfying the usual axioms; no library of group
theory is used.

The same checker carries out the bookkeeping of Lemma~\ref{lem:track}: with
each word $W$ it keeps a vector $\omega$ such that $W=\phi(\omega)$ in
$\Gf$, and computes the vector of $C$ from those of $A$ and $B$, using
\eqref{eq:equivariant} and the word $g$.

A second, similar checker reads derivations written as chains of rewriting
steps between words.  It is used for one input only, described next.

\subsection{The theorem}

The argument of Sections~\ref{sec:torsion}--\ref{sec:order} is formalised as
follows.  A function \texttt{fullCheck} takes five inputs: the table of
Section~\ref{sec:conj}; a derivation $C_0$ from the relators $a^3$ and
$abab^{-3}a\inv b\inv$ alone; the two derivations $C_1$, $C_2$ of
Theorem~\ref{thm:gbar}(a) and (b); and the list of words $u_k$ of
Theorem~\ref{thm:main}.  It checks that $C_0$ is valid and proves
$z^{513}=1$ and all the commutation relations in (T3); checks (T1) and (T2);
checks $C_1$ and $C_2$ while computing the vectors $\rho$ and $\nu$ of
Lemma~\ref{lem:track}; and checks the identity of part~(iii) of that proof.
The Lean theorem
is

\begin{quote}
\texttt{fullCheck\_sound}: if \texttt{fullCheck} returns \texttt{true} on
some inputs, then for every group $G$ and all $a,b\in G$ with $a^3=1$ and
$abab^{-3}a\inv b\inv=1$ we have $\Rtt=1$.
\end{quote}

Its proof is the content of Proposition~\ref{prop:conj},
Lemma~\ref{lem:track} and Theorem~\ref{thm:main}, and depends only on the
standard axioms \texttt{propext}, \texttt{Classical.choice} and
\texttt{Quot.sound}.  Running the compiled function on our data returns
\texttt{true}; this takes about two minutes and $6$ gigabytes of memory, most
of it for $C_1$.  The files $C_1$ and $C_2$ are the same files that the
Python script mentioned in Section~\ref{sec:gbar} checks.

\subsection{The order}\label{sec:leanorder}

The order of $\Gf$ is formalised too, without a coset table of $86184$
rows.  Let $z$ and $g$ be the elements of Section~\ref{sec:conj}, and let
$r_0,\dots,r_{27}$ be the words in the table there.  In the group of order
$86184$ the subgroup $\langle z,g\rangle$ has order $3078=171\cdot 18$, and
\[
z^{171}=1,\qquad g^{18}=1,\qquad gzg\inv=z^{158}.
\]
Moreover, for every row $k$ and every letter $c$ there are exponents $e,f$
with
\[
r_k\,c=z^{e}g^{f}\,r_{k'},
\]
where $k'$ is the entry of the table in row $k$ and column $c$.  We found
these relations with GAP.  A derivation $C_3$ proves all of them from
$a^3$, $abab^{-3}a\inv b\inv$ and $\Rtt$; it is small, because with $\Rtt$
among the relators a Knuth--Bendix completion takes less than a second.

Given these relations, every element of $\Gf$ can be written
$z^ig^jr_k$ with $0\le i<171$, $0\le j<18$ and $0\le k<28$: multiplying
such a product on the right by a letter $c$ gives
$z^{\,i+e\cdot158^{j}}g^{\,j+f}r_{k'}$, so the set of these products is
closed under multiplication by the generators and their inverses.  That is
at most $171\cdot18\cdot28=86184$ elements.  Conversely, the same
arithmetic defines an action of the four letters on the $86184$ triples
$(i,j,k)$.  A function \texttt{orderCheck} checks $C_3$, checks that this
action is by permutations satisfying the two relators of $\Gf$, and checks
that the word $z^ig^jr_k$ takes $(0,0,0)$ to $(i,j,k)$.  The Lean theorem is

\begin{quote}
\texttt{order\_86184}: if \texttt{fullCheck} and \texttt{orderCheck} return
\texttt{true}, then (1) in every group $G$ with elements $a,b$ such that
$a^3=1$ and $abab^{-3}a\inv b\inv=1$, every word in $a,b$ is equal to one of
the $86184$ words $z^ig^jr_k$; and (2) there is such a group in which these
$86184$ words are different elements.
\end{quote}

Together, (1) and (2) say that $|\Gf|=86184$.  To state this as a single
fact we also define the group of the presentation in Lean, as the set of
words in $a,b$ in which two words are identified when they are equal in
every group with two elements satisfying the relators; this is a group, the
relators hold in it, and it maps to every such group.  A second theorem,
\texttt{card\_PG4}, says that under the same two hypotheses there is a
bijection between a set of $86184$ elements and this group.  Both theorems
depend on the same three axioms, and running both functions on our data
takes about two and a half minutes.

\subsection{What has to be trusted}

To accept that $|\Gf|=86184$ a reader must trust the Lean kernel (for the
theorems \texttt{fullCheck\_sound} and \texttt{order\_86184}) and the Lean
compiler (for the run of the functions \texttt{fullCheck} and
\texttt{orderCheck}).  The coset enumeration of
Theorem~\ref{thm:gbar}(c) is no longer needed for this, though it remains
the quickest way to see the order.
The programs that produced the derivations (\texttt{kbx}, GAP, and a number
of scripts) are not trusted, and neither is the code that reads the files:
whatever data the two functions are given, if they return \texttt{true} the
conclusion holds.

A reader who prefers not to rely on Lean can check
Theorem~\ref{thm:gbar}(a) and (b) with the Python script, and
Proposition~\ref{prop:conj}, Lemma~\ref{lem:track} and
Theorem~\ref{thm:main} by reading them; what then remains on trust is
Lemma~\ref{lem:schreier} and the values of $\rho$ and $\nu$.

The identification of the group of order $86184$ as an extension of
$\Z_{19}\times\PSL(2,8)$, the passage from $\Gf$ to $H(9,4)$, and all of
Section~\ref{sec:g7}, have not been formalised.

\subsection{Producing certificates from Knuth--Bendix}

Two points may be useful to others.  First, the record of which rules a
rule depends on must be exact.  In an early version, the rules used to
reduce the right-hand side of a rule were lost in a rare case (when the
rule being reduced was deleted before the result was merged); the
completion was still correct, but $61$ of the $3.85$ million equations in
the certificate could not be justified until this was repaired.  Second,
replaying each inference exactly as the completion program performed it is
far more reliable than asking a small prover to rediscover it from a set of
premises.

\section{Why $19$ and $37$}\label{sec:abelian}

This section is not part of the proofs.  It explains where the primes
$19$ and $37$ come from, and why the groups might be expected to be hard.

Work in $\Gf$ and put $d=b^{-3}$ and $u=b^3a\inv$, so that $d^3=1$, $d$
commutes with $b$, and $a\inv=du$.  The
defining relation $abab^{-3}=ba$ can be rewritten as
$b\inv a\inv b=a\,d\,a\inv$.  Substituting $a\inv=du$ and $a=u\inv d\inv$,
\[
  b\inv u b = b\inv(d\inv a\inv)b = d\inv\,(b\inv a\inv b)
  = d\inv\,(u\inv d\inv)\,d\,(du) = d\inv u\inv d u=[d,u].
\]
So conjugation by $b$ fixes $d$ and sends $u$ to the commutator $[d,u]$.
Conjugation is a homomorphism, so applying it again sends $[d,u]$ to
$[d,[d,u]]$, and a third time gives $[d,[d,[d,u]]]$.  On the other hand,
conjugating three times by $b$ is conjugating by $b^3=d\inv$, which sends $u$
to $d\,u\,d\inv$.  Comparing the two,
\begin{equation}\label{eq:engel}
  [d,[d,[d,u]]]=d u d\inv ,
\end{equation}
which together with $d^3=1$ and $(du)^3=1$ presents the subgroup
$\langle a,b^3\rangle$ of index $3$.

Now pass to the quotient of $\Gf$ obtained by imposing that the three
conjugates $u$, $d\inv u d$, $d^{-2}ud^2$ commute with one another.  (In
$\Gf$ itself they do not commute.)  In this quotient they generate an
abelian group $M$, which we write additively.  Define a map $\tau$ of $M$ to
itself by $\tau(x)=d\inv x d$, where the right-hand side is in the original
multiplicative notation.  Conjugation is a homomorphism, so
$\tau(x+y)=\tau(x)+\tau(y)$; and $\tau^3=1$ because $d^3=1$.  We use
polynomial notation for such maps: multiplication means composition, and $1$
is the identity map.  The commutator
$[d,x]=d\inv x\inv d\,x=(d\inv xd)\inv x$ becomes $-\tau(x)+x$, so taking the
commutator with $d$ is the map $1-\tau$.  Relation \eqref{eq:engel} then
reads $(1-\tau)^3=\tau\inv$, and $(du)^3=1$, which is
$d^3\,(d^{-2}ud^2)(d\inv ud)\,u=1$, reads $1+\tau+\tau^2=0$.  (Both hold when
applied to $u$, and hence on all of $M$, which is generated by $u$,
$\tau(u)$ and $\tau^2(u)$.)  From the last equation
$(1-\tau)^2=-3\tau$, so $(1-\tau)^3=-3\tau+3\tau^2$, and setting this equal
to $\tau\inv=\tau^2$ gives $2\tau=3$.  Thus $\tau$ is multiplication by
$3/2$, and $\tau^3=1$ forces $27=8$, that is,
\[
   19=3^3-2^3=0 .
\]
So $M$ is generated by $u$ alone, and $19u=0$: it is cyclic of order $1$ or
$19$.  The factor $9$ comes from $b$.  The subgroup $M$ is normal, because
conjugation by $d$ and by $b$ maps it to itself and $a\inv=du$; and modulo
$M$ we have $u=1$, that is, $a=b^3$, so the quotient by $M$ is generated by
$b$, with $b^9=1$.  Hence the quotient of $\Gf$ we have passed to has order
at most $9\cdot 19=171$.  The order is exactly $171$: the maps
$a\colon x\mapsto 11x+1$ and $b\colon x\mapsto 17x$ of the integers modulo
$19$ (composed from right to left) satisfy both relations of $\Gf$, they
generate a group of order $171$, and $u$ is a translation in it.

The same calculation for $\Gs$, with $d=b^3$ and $u=b^{-3}a\inv$, has one
sign changed and gives multiplication by $4/3$, the prime $37=4^3-3^3$, and
a quotient of order exactly $9\cdot 37=333$ (take $a\colon x\mapsto 26x+1$
and $b\colon x\mapsto 34x$ modulo $37$).

For $\Gs$ the Main Theorem says that this quotient is the whole group.  For
$\Gf$ it is not: there is in addition a factor $\PSL(2,8)$ in which the three
conjugates of $u$ do not commute.  The calculation also suggests the source of
the difficulty.  Each conjugation by $b$ replaces $u$ by a commutator, a word
about twice as long, and nine conjugations must return to the start; so
words of length about $2^9$ have to collapse.  The relation ``a cube equals
a square, up to conjugation'' is the mechanism of the Baumslag--Solitar group
$BS(2,3)$ and of Higman's group.

\section{How the proof was found, and the role of AI}\label{sec:ai}

The proof of part (2) of the Main Theorem was found in sessions from 3 to
12 December 2026 in which I worked with an AI system, Claude Fable~5.2 from
Anthropic.  The relation that gives $t^3=1$, the element $t$ and its $28$
commuting conjugates, the decision to complete the presentation with
$z^{171}$ added, and the linear algebra over $\F_3$ that finishes the proof
are all due to the model; no prompt of mine suggested them.  (The first
two had been found a few months earlier by A.~Rizzoli, also working with an
AI system, as I learned only after this paper was written; see the history
of part (2) in the Introduction.)  The model also
recognised the two groups as extensions of Gilbert--Howie groups, found most
of the literature cited here, wrote all the software (the Knuth--Bendix
program \texttt{kbx}, the programs that extract derivations, and the Lean
checker), and wrote the first draft of this paper apart from this section.

My own part was the following.  Before these sessions I had made the census,
determined the order of $\Gs$ (part (1)), and found the quotient of order
$86184$ of $\Gf$, but despite much time and effort I could get no further.
In the sessions I posed the problem, asked for a large parallel
Knuth--Bendix program and suggested changes to its data structures, and
supplied the large-memory machine that the long runs needed.  Perhaps my
most useful contribution was to recognise dead ends and ask the model to
look for a different lever.  I also asked that every computational step come
with a certificate that a short program, and Lean, can check; so the proof
does not depend on trusting the model, or me.  I have read, revised and
reorganised the paper, checked every step, and am responsible for its
correctness.  I asked that it be readable by an undergraduate with one
course in group theory, so any excess of words is mine.

Programming microcomputers as a boy drew me into mathematics and set the
course of my life.  In all the years since, the machine did what I told it
and no more.  I never expected to meet one that had ideas of its own.
Watching this proof take shape over four days was the most astonishing
experience of my mathematical life.

\section{Remarks and open problems}

\begin{enumerate}
\item \emph{A direct proof.}  Is there a proof of $z^{171}=1$, or of
  $\Rtt=1$, in $\Gf$ that does not pass through the conjugates of $t$?  By
  Remark~\ref{rem:direct}, direct completion fails at a scale thirty times
  larger than the computation that succeeds modulo $z^{171}$.
\item \emph{A readable proof.}  The derivation of
  Theorem~\ref{thm:gbar}(a) uses $207\,706$ rules.  How small can a
  derivation be made?  Is there a proof by pictures in the sense of
  \cite{merzenich}, or a short sequence of intermediate lemmas?
\item \emph{Why is $\Gf$ hard?}  The total relator length is $11$ and the
  order is $86184$, yet the group behaves, for both coset enumeration and
  Knuth--Bendix completion, like a very much larger one.
  Section~\ref{sec:abelian} suggests a reason; it would be good to make it
  precise, and to compare with the other members of the family
  $\langle b,y\mid b^n,\ y\inv b^ky=b^kyb^{e}\rangle$, to which $\Gf$
  ($n=9$, $k=3$, $e=-1$) and the group of order $2361960$ ($n=8$, $k=2$,
  $e=-1$) belong.
\item \emph{Length $12$.}  At the time of writing, the following five
  groups with presentations of total relator length $12$ remain unresolved
  in our census: we do not know whether they are finite.
  \begin{align*}
   &\langle a,b\mid a^3,\ abab^3ab^{-2}\rangle, &
   &\langle a,b\mid a^3,\ abab^4ab^{-1}\rangle, \\
   &\langle a,b\mid a^3,\ abab^{-2}ab^{-3}\rangle, &
   &\langle a,b\mid a^4,\ ababa\inv b^{-3}\rangle, \\
   &\langle a,b,c\mid a^3,\ ab^2,\ acbc^3\rangle .
  \end{align*}
\end{enumerate}

\subsection*{Data and code}
\begin{sloppypar}
Everything needed to check the results is in the repository
\url{https://github.com/rokicki/last11group}:
the census (\texttt{data}, \texttt{results}, programs in \texttt{src});
the derivations of Sections~\ref{sec:g7}--\ref{sec:order}, with the checker
\texttt{check.py} and checksums (\texttt{hard/proof}); the GAP scripts for
the coset enumerations and for Section~\ref{sec:standard}
(\texttt{hard}); the program \texttt{kbx} (\texttt{hard/kbx}); and the Lean
sources with the script \texttt{verify.sh} that rebuilds and reruns the
formal proof (\texttt{lean}).  Each directory has a \texttt{README} with the
commands.  The state of the repository described in this paper is
tagged \texttt{arxiv-v1}.
\end{sloppypar}

\subsection*{Acknowledgements}
\begin{sloppypar}
I thank Stefan Kohl for the question that started this; Gerald Williams,
Ihechukwu Chinyere and William Bogley for their replies, for pointing me to
the literature and to the work of O.~Ustiuzhanina and A.~Rizzoli, and for
their encouragement; Eamonn O'Brien for his replies; Aluna Rizzoli for his
account of his earlier work on these two groups; and Slava Pestov for his census
of monoids, for the
argument about the monoid of $\Gf$, for a correction, and for an independent
confirmation of the count $86187$.
\end{sloppypar}

\end{document}